\documentclass[12pt]{amsart}
\usepackage{amsmath,amsfonts,amssymb}
\numberwithin{equation}{section}

\newtheorem{theorem}{Theorem}[section]
\newtheorem{lemma}[theorem]{Lemma}

\newtheorem{proposition}[theorem]{Proposition}

\newtheorem{definition}[theorem]{Definition}

\DeclareMathOperator{\Det}{Det} \DeclareMathOperator{\Tr}{Tr}
\DeclareMathOperator{\Ad}{Ad}

\DeclareMathOperator{\Arg}{Arg}

\title [The harmonic representation...]{ The harmonic representation of $SU(p,q)$ as a restriction of the metaplectic representation: Complex Weyl symbols of representation 
operators }
\author {Benjamin Cahen}
\address{Universit\'e de Lorraine, Site de Metz, UFR-MIM,
D\'epartement de math\'ematiques,
B\^atiment A,
3 rue Augustin Fresnel, BP 45112,
57073 METZ Cedex 03, France.}
\email{benjamin.cahen@univ-lorraine.fr}


\begin{document}

\maketitle

\begin{abstract} The harmonic representation is a distinguished (unitary) representation of  $SU(p,q)$ which appears both in mathematics and physics. In this note, we give explicit formulas for the complex Weyl symbols of the harmonic representation operators by using known results for the metaplectic representation operators. We
study covariance of the complex Weyl correspondence with respect to the harmonic representation. We obtain similar results for the extended harmonic representation of the 
semidirect product $H\rtimes SU(p,q)$ where $H$ is the $(2p+2q+1)$-dimensional Heisenberg group. 
As an application, we connect the extended harmonic representation with a coadjoint
orbit of $H\rtimes SU(p,q)$. 
\end{abstract}

\vspace{1cm}

\section {Introduction} \label{sec:intro}
The metaplectic representation is
a projective unitary representation of the symplectic group $Sp(n,{\mathbb R})$ which 
is of great importance both in mathematics (harmonic analysis, number theory) and in physics
(optics, quantum mechanics), see  \cite[Chapter IV]{Fo} and \cite[Chapter I, Section 12]{GS}.

We can introduce the metaplectic representation as follows. Let $H_n$ be  the $(2n+1)$-dimensional (real) Heisenberg group. The natural action of $Sp(n,{\mathbb R})$ on 
${\mathbb R}^{2n}$ gives rise to an action of $Sp(n,{\mathbb R})$ on $H_n$ leaving  invariant the central elements of $H_n$. This action then induces an action of $Sp(n,{\mathbb R})$
on the generic representations (that is, the non degenerate unitary irreducible representations) of $H_n$ on the Fock space $\mathcal F$. Let $k\cdot \rho$ denote the action of 
$k\in Sp(n,{\mathbb R})$ on the generic representation $\rho$ of $H_n$.
Then $k\cdot  \rho$
and $ \rho$ are unitarily equivalent representations and there exists a unitary operator $\sigma(k)$ on $\mathcal F$ (defined up to a unit scalar) such that 
\begin{equation}\label{eq:inter}(k\cdot  \rho)(h)\sigma(k)=\sigma(k) \rho(h)\end{equation}
for each $h\in H_n$. The map $\sigma$ is \textit{the metaplectic representation} of $Sp(n,{\mathbb R})$ \cite{Fo}.

On the other hand, given two positive integers $p$ and $q$ such that $p+q=n$, the group
$SU(p,q)$ acts naturally on ${\mathbb C}^n\simeq {\mathbb R}^{2n}$, hence on $H_n$ and
on the generic representations of $H_n$. By proceeding as previously, we can obtain a
unitary representation $\sigma'$ of $SU(p,q)$ called \textit{the harmonic representation} \cite{CaHarm, Da, L}. The irreducible components of $\sigma'$ called \textit{the ladder representations} are of some interest in physics, see \cite{LMN}.

The harmonic representation of $SU(p,q)$ can be studied independently of the metaplectic representation as in \cite{CaHarm, L}. Alternatively, we can use an embedding of $SU(p,q)$
in $Sp(n,{\mathbb R})$ and study the harmonic representation as a restriction of the metaplectic representation \cite{KVe}. In this spirit, we introduce in this short note an embedding of $SU(p,q)$ in a subgroup $S$ of $SU(n,n)$ which is isomorphic to $Sp(n,{\mathbb R})$. This allows us to rely on results from \cite{CaComp, CaExt} about the metaplectic representation and the extended metaplectic representation on the Fock space
in connection with the complex Weyl correspondence in order to directly obtain similar results for the harmonic representation. Recall that the complex Weyl calculus $W$ is the correspondence between operators on $\mathcal F$ and functions on ${\mathbb C}^n$ obtained by translating the usual Weyl correspondence
(see \cite{Fo}, \cite{Ho1}) by means of the Segal-Bargmann transform. 

More precisely, the results in question are
\begin{enumerate} \item Explicit formulas for the kernel of $\sigma'(k)$, $k\in SU(p,q)$;
\item Explicit formulas for the complex Weyl symbols of $\sigma'(k)$, $k\in SU(p,q)$ and of
$d\sigma'(X)$, $X\in {\mathfrak s}{\mathfrak u}(p,q)$;
\item A proof of the covariance of the complex Weyl correspondence with respect to $\sigma'$;
\item Denoting by $\pi'$ the extended harmonic representation of $G':=H_n\rtimes SU(p,q)$,
 some explicit formulas for the complex Weyl symbols of $\pi'(g)$ for $g\in G'$ and of
$d\pi'(X)$ for $X$ in the Lie algebra of $G'$;
\item Covariance property of the complex Weyl correspondence with respect to $\pi'$ (for a suitable action of $G'$ on ${\mathbb C}^n$).
\end{enumerate}

In particular, we recover some results from \cite{CaHarm, CaHarm2}. Moreover, we prove that
$\sigma'$ is in some sense characterized by the covariance property of the complex Weyl correspondence. Also, we show that the complex Weyl correspondence can be used to connect
$\pi'$ with a coadjoint orbit of $G'$ in the spirit of the Kirillov method of orbits \cite{Kir}.

This note is organized as follows. Section \ref{sec:2} is devoted to generalities
about the non degenerate unitary irreducible representations of $H_n$ on the Fock space
and the complex Weyl correspondence. In Section \ref{sec:3}, we introduce the metaplectic representation $\sigma$ and the extended metaplectic representation $\pi$ and we review some results from \cite{CaComp, CaExt}. Embeddings of $SU(p,q)$ to $S$ and of $G'$ to the Jacobi group $H_n\rtimes S$ are introduced in Section \ref{sec:4}, which is quite technical
and can be considered as a preparation for the following ones. In  Section \ref{sec:5}, we study the covariance of the harmonic representation and of the extended harmonic representation. In Section \ref{sec:6}, we translate the results of \cite{CaComp, CaExt} about the complex Weyl symbols of the metaplectic representation operators in order to obtain similar results for the complex Weyl symbols of the harmonic representation operators. Finally, in Section \ref{sec:7}, we connect $\pi'$ with some coadjoint orbit of $G'$ and show that the complex Weyl correspondence is then a \textit{Stratonovich-Weyl correspondence} for $\pi'$ in the sense of 
\cite{GB, St}.

\section {Complex Weyl correspondence on the Fock space} \label{sec:2}
Here we introduce the Bargmann-Fock
model for the unitary irreducible (non-degenerate)
representations of the Heisenberg group, see \cite{Fo}. We follow more or less \cite{CaComp}, see also \cite{CaTo, CaTs} .

For each $z,\,w \in {\mathbb C}^{n}$, we denote $zw:=\sum_{k=1}^nz_kw_k$. For each $z, z',w,w'\in {\mathbb C}^{n}$, let
\begin{equation*}\omega
((z,w),(z',w'))=\tfrac{i}{2}(zw'-z'w).
\end{equation*}

Then the $(2n+1)$-dimensional real Heisenberg group is 
\begin{equation*}H_n:=\{((z,{\bar
z}),c)\,:\,z\in {\mathbb C}^n, c\in {\mathbb R}\}\end{equation*} 
with the
multiplication law
\begin{equation*}((z,{\bar
z}),c)\cdot ((z',{\bar z'}),c')=((z+z',{\bar z}+{\bar
z'}),c+c'+\tfrac{1}{2}\omega ((z,{\bar z}),(z',{\bar
z'}))).\end{equation*}

Let $\lambda>0$. By the Stone-von Neumann
theorem, there exists a unique (up to unitary equivalence) unitary
irreducible representation $\rho_{\lambda}$ of $H_n$ whose restriction to the center
of $H_n$ is the character $((0,0),c)\rightarrow e^{i\lambda c}$
\cite{Tay}. 
The Bargmann-Fock realization of $\rho_{\lambda}$ is defined as follows \cite{Barg}. 

Let ${\mathcal F}_{\lambda}$ be the Hilbert space of all holomorphic functions $f$
on ${\mathbb C}^n$ such that \begin{equation*}\Vert f\Vert^2
:=\int_{{\mathbb C}^n} \vert f(z)\vert^2\, e^{-\lambda \vert
z\vert^2/2}\,d\mu_{\lambda} (z) <+\infty\end{equation*} where
 $d\mu_{\lambda}(z):=(2\pi
)^{-n}{\lambda}^n\,dm(z)$. Here we write $z=x+iy$ with $x$ and $y$ in ${\mathbb
R}^n$ and $dm(z):= dx\,dy$ is the standard Lebesgue measure on ${\mathbb
C}^n$.

Then 
\begin{equation}\label{eq:rho} ({\rho}_{\lambda}(h)f)(z)=\exp \left(i\lambda c_0+\tfrac{\lambda}{2}\bar{z_0}z-\tfrac{\lambda}{4}\vert z_0\vert^2\right)\,f(z- z_0) \end{equation}
for each $h=((z_0,\bar{z_0}), c_0)\in H_n$ and $z\in {\mathbb C}^n$.

For each $z\in {\mathbb C}^n$, define the \textit {coherent state}
$e_z(w)=\exp (\lambda{\bar z}w/2)$. Then we have 
$f(z)=\langle f,e_z\rangle$ for each $f\in {\mathcal
F}_{\lambda}$ (reproducing property).

Let $A$ be an operator on ${\mathcal
F}_{\lambda}$. We have
\begin{align*}
A\,f(z)&=\langle A\,f\,,\,e_z \rangle 
  =\langle f\,,\,A^{\ast}\,e_z\rangle  \\
&=\int _{{\mathbb C}^n}\,f(w)\overline {A^{\ast}\,e_z(w)}\,e^{-\lambda \vert
w\vert^2/2}\,d\mu_{\lambda} (w) \\
&=\int _{{\mathbb C}^n}\,f(w)\overline {\langle A^{\ast}\,e_z,e_w\rangle}\,e^{-\lambda \vert
w\vert^2/2}\,d\mu_{\lambda} (w) \\
&=\int _{{\mathbb C}^n} \,f(w)\,\langle Ae_w,e_z\rangle \,e^{-\lambda \vert
w\vert^2/2}\,d\mu_{\lambda}(w).\\ 
\end{align*}
Hence the
kernel of $A$ is the function
\begin{equation} k_A(z,w)=\langle Ae_w,e_z\rangle .\end{equation}

Now, we introduce the complex Weyl correspondence from a 
Stratonovich-Weyl quantizer \cite{AU1, CaTo, GB}.

We first consider the parity operator $R$ on ${\mathcal F}_{\lambda}$ defined by
\begin{equation*}(Rf)(z)=2^nf(-z). \end{equation*}

We define
\begin{equation*}\Omega(z):=\rho_{\lambda}((z,{\bar z}),0)R\rho_{\lambda}((z,{\bar z}),0)^{-1} \end{equation*} for each $z\in {\mathbb C}^n$. 
Then we have
\begin{equation}\label{eq:om}(\Omega(z)f)(w)=2^n\exp \left({\lambda}(w{\bar z}-\vert z\vert^2)\right) f(2z-w) \end{equation}
for each $z, w\in {\mathbb C}^n$ and $f\in {\mathcal F}_{\lambda}$. 
The map $\Omega$ is called a \textit{Stratonovich-Weyl quantizer}.
Thus for each trace class operator $A$ on ${\mathcal F}_{\lambda}$, we define 
\begin{equation*} W(A)(z):=\Tr(A\Omega(z))\end{equation*}
for each $z \in {\mathbb C}^n$.

Then we have the following integral formula for $W$.

\begin{proposition} \label{prop:intW} For each trace class operator $A$ on ${\mathcal F}_{\lambda}$
and each $z \in {\mathbb C}^n$, we have
\begin{equation} \label{eq:intWsym}
W(A)(z)=2^n\int_{{\mathbb C}^n}k_A(z+w,z-w)\exp \left(\tfrac{\lambda}{2}\left(-z{\bar z}-w{\bar w}+z{\bar w}-{\bar z}w\right)\right) d\mu_{\lambda}(w).\end{equation}
\end{proposition}

\begin{proof} See see \cite{CaTo, CaTs} and also \cite[Example 2.2 and Example 4.2]{AU1}.
\end{proof}

This integral formula can be used to extend $W$ to wider classes of operators on ${\mathcal F}_{\lambda}$, as for instance Hilbert-Schmidt operators or 
differential operators with polynomial coefficients \cite{CaExt}.

The connection between $W$ and the classical Weyl correspondence is detailed in \cite{CaComp}.

\section{The metaplectic representation} \label{sec:3}

Consider the group $S:=Sp(n,{\mathbb C})\cap SU(n,n)$
which is isomorphic to $Sp(n,{\mathbb R})$ via the map $M\rightarrow UMU^{-1}$
where $U:=\left(\begin{smallmatrix} I_n&iI_n\\
I_n&-iI_n\end{smallmatrix}\right)$, see \cite{Fo}, p. 175.
Then $S$ consists of all matrices
\begin{equation*}k=\begin{pmatrix} P&Q\\
{\bar Q}&{\bar P}
\end{pmatrix}, \quad P,Q\in M_n({\mathbb C}),\quad PP^{\ast}-QQ^{\ast}=I_n,\quad PQ^t=QP^t,
\end{equation*}
the subscript 't' denoting transposition. 

We also have
\begin{equation*}P^{\ast}P-Q^t{\bar Q}=I_n,\quad \quad P^{\ast}Q=Q^t{\bar P}.
\end{equation*}
This implies, in particular, that $P^{-1}Q$ and ${\bar Q}P^{-1}$ are symmetric.

The group $S$ acts on ${\mathbb C}^n$ by 
\begin{equation*}k(z,{\bar z})=(Pz+Q{\bar z},{\bar Q}z+{\bar P}{\bar z})\end{equation*}
where $k=\left(\begin{smallmatrix} P&Q\\
{\bar Q}&{\bar P}\end{smallmatrix}\right)$. Then $\omega$ is invariant for the action of $S$,
that is, we have
\begin{equation*}\omega (k(z,{\bar z}),k(z',{\bar z'}))=\omega ((z,{\bar z}),(z',{\bar z'}))
\end{equation*} for each $z,z'\in {\mathbb C}^n$. We denote
$kz=Pz+Q{\bar z}$.
Thus $S$ also acts on $H_n$ by $k\cdot ((z,{\bar z}),c)=(k(z,{\bar
z}),c)$. 

For each $k=\left(\begin{smallmatrix} P&Q\\
{\bar Q}&{\bar P}\end{smallmatrix}\right)\in S$, let $\sigma(k)$ be the operator
on ${\mathcal F}_{\lambda}$ with kernel
\begin{equation}\label{eq:bk} b_k(z,w)=(\Det P)^{-1/2}\exp \left(\tfrac{\lambda}{4}\left(
z({\bar Q}P^{-1}z)+2(P^{-1}z){\bar w}-{\bar w}(P^{-1}Q{\bar w})\right)\right).
\end{equation}
where $z^{1/2}$ as the principal determination of the square-root.
Then we have the following result due to Itzykson \cite{Itz}, see also \cite{CaComp, Fo}.
\begin{proposition} \label{propsigma} \begin{enumerate}
\item For each $k, k'\in S$, we have $\sigma(kk')=\pm \sigma(k)\sigma(k')$;
\item For each $k\in S$, $\sigma(k)$ is unitary;
\item For each $k\in S$ and $h\in H_n$, we have $\rho_{\lambda}(k\cdot h)\sigma(k)=
\sigma(k)\rho_{\lambda}( h)$.
\end{enumerate}
\end{proposition}

We can also give a formula for the kernel of $d\sigma(X)$ for $X\in {\mathfrak s}$. Here we denote by ${\mathfrak s}$ the Lie algebra of $S$.

\begin{proposition} \rm{\cite{CaComp}} \label{propdsigma} 
Let $X=\bigl(\begin{smallmatrix} A&B\\
{\bar B}&{\bar A} \end{smallmatrix}\bigr)\in {\mathfrak s}$.
The kernel of $d\sigma(X)$ is
\begin{equation*} b_X(z,w)=\left(-\tfrac{1}{2}\Tr(A)+\tfrac{\lambda}{4}z({\bar B}z)-
\tfrac{\lambda}{2}(Az){\bar w}-\tfrac{\lambda}{4}{\bar w}(B{\bar w})\right)\exp \left(\tfrac{\lambda}{2}z{\bar w}\right);\end{equation*}
\end{proposition}

The (multi-dimensional) Jacobi group is the semi-direct product $G:=H_n\rtimes S$ 
with respect to the action of $S$ on $H_n$  \cite{Bern}, \cite{CaPad2}, \cite{Ne}. 
The elements of $G$ can be written as $((z,{\bar
z}),c,k)$ where $z\in {\mathbb C}^n$, $c\in {\mathbb R}$ and $k\in
S$. The multiplication of $G$ is then given by
\begin{equation*}((z,{\bar
z}),c,k)\cdot ((z',{\bar z'}),c',k')=((z,{\bar z})+k(z',{\bar
z'}),c+c'+\tfrac{1}{2}\omega ((z,{\bar z}),k(z',{\bar
z'})),kk').\end{equation*} 

Also, we denote by 
${\mathfrak g}$ the Lie algebra of $G$. The elements of ${\mathfrak g}$
can be written as $\bigl((z,{\bar z}),c,\bigl(\begin{smallmatrix} A&B\\
{\bar B}&{\bar A}\end{smallmatrix}\bigr)\bigr)$.

The extended metaplectic representation $\pi$ of $G$ is then defined by
\begin{equation*}\pi(h,k):=\rho_{\lambda}(h)\sigma(k), \quad \quad (h,k)\in G.\end{equation*}

The fact that $\pi$ is a (projective) unitary representation of $G$ follows from Proposition \ref{propsigma}. Moreover, $\pi$ is irreducible since $\sigma$ is.

\section{Some technicalities} \label{sec:4}

In this section, we first introduce an embedding of $SU(p,q)$ to $S$. The action of $S$ on
${\mathbb C}^n$ then induces an action of $SU(p,q)$ on ${\mathbb C}^n$ that can be compared with the natural action of $SU(p,q)$ on ${\mathbb C}^n$. This leads us to consider
a slightly different model for the Heisenberg group and its generic representations.

\subsection{Embedding} Consider the map 
\begin{equation*}j:\,k=\begin{pmatrix}A&B\\C&D\end{pmatrix}\in SU(p,q) \rightarrow
j(k):=\begin{pmatrix}A&0&0&B\\
0&{\overline D}&{\overline C}&0\\
0&{\overline B}&{\overline A}&0\\
C&0&0&D\\
\end{pmatrix}\in S \subset SU(n,n). \end{equation*}
Then $j$ is a group isomorphism from $SU(p,q)$ onto a subgroup $S_0$ of $S$.

\subsection{Actions on ${\mathbb C}^n$} We denote by $kz$ the natural action of $k\in 
SU(p,q)$ on $z\in {\mathbb C}^n$ (here 'natural' means that $kz$ is just the matrix multiplication 
of $k$ by $z$ seen as a column matrix). Also, we write $z\in {\mathbb C}^n$ as $z=(z_1,z_2)$
with $z_1\in {\mathbb C}^p, z_2\in {\mathbb C}^q$ and we denote $s(z)=(z_1, \bar{z_2})$.

We also write the action of $SU(p,q)$ on ${\mathbb C}^n$ as $k(z, {\bar z})=(kz, \overline {kz})$.

Let $k=\bigl(\begin{smallmatrix} A&B\\
C&D\end{smallmatrix}\bigr)\in SU(p,q)$ and $z=(z_1,z_2)\in  {\mathbb C}^n$. On the one hand, we have
\begin{equation*}j(k)z=\begin{pmatrix}A&0\\0& {\bar D}\end{pmatrix}\begin{pmatrix}z_1\\z_2\end{pmatrix}+\begin{pmatrix}0&B\\{\bar C}& 0\end{pmatrix}\begin{pmatrix}\bar{z_1}\\\bar{z_2}\end{pmatrix}=\begin{pmatrix}Az_1+B\bar{z_2}\\{\bar C}\bar{z_1}+{\bar D}z_2\end{pmatrix}.\end{equation*}
On the other hand, the natural action of $k\in 
SU(p,q)$ on $z=(z_1,z_2)\in {\mathbb C}^n$ is given by
\begin{equation*}kz=\begin{pmatrix}A&B\\C& D\end{pmatrix}\begin{pmatrix}z_1\\z_2\end{pmatrix}=
\begin{pmatrix}Az_1+Bz_2\\C z_1+Dz_2\end{pmatrix}.\end{equation*}
Then we get
\begin{equation}\label{eq:actions} ks(z)=s(j(k)z).\end{equation}

\subsection{Invariant forms} We define the form $\omega'$ by

\begin{equation*}\omega' ((z,{\bar z}),(z',{\bar
z'}))=\omega ((s(z),\overline {s(z)}),(s(z'),\overline {s(z')})), \quad z, z'\in {\mathbb C}^n. \end{equation*}

Since $\omega$ is $S$-invariant (see Section \ref{sec:3}), we deduce from Equation \ref{eq:actions} that $\omega'$ is $SU(p,q)$-invariant, that is, we have
\begin{equation*}\omega' ((kz,\overline{ kz}),(kz',\overline{ kz'}))=\omega' ((z,{\bar z}),(z',{\bar z'}))\end{equation*}
for each $k\in SU(p,q)$ and $z, z'\in {\mathbb C}^n$.

\subsection{Heisenberg group and representations} Let $H_n'$ be the Heisenberg group
\begin{equation*}H'_n:=\{((z,{\bar
z}),c)\,:\,z\in {\mathbb C}^n, c\in {\mathbb R}\}\end{equation*} 
with the
multiplication 
\begin{equation*}((z,{\bar
z}),c)\cdot ((z',{\bar z'}),c')=((z+z',{\bar z}+{\bar
z'}),c+c'+\tfrac{1}{2}\omega' ((z,{\bar z}),(z',{\bar
z'}))).\end{equation*}
The action of $SU(p,q)$ on ${\mathbb C}^n$ gives rise to the action of $SU(p,q)$ on $H'_n$ defined by
\begin{equation*}k\cdot ((z,{\bar
z}),c)=((kz,\overline{kz}),c).\end{equation*}

Then the map  ${\tilde s}: H_n\rightarrow H_n'$ defined by
\begin{equation*}{\tilde s}((z,{\bar
z}),c)=((s(z),\overline{s(z)}),c)\end{equation*} is a group isomorphism and ${\tilde s}$
intertwines the action of $k\in SU(p,q)$ on $H'_n$ and the action of $j(k)\in S$ on $H_n$, that is, we have ${\tilde s}(j(k)\cdot h)=k\cdot {\tilde s}(h)$ for each $h\in H_n$ 
and $k\in SU(p,q)$.

Moreover, $\rho_{\lambda}':=\rho_{\lambda}\circ {\tilde s}^{-1}$ is a generic representation
of $H_n'$. More precisely, we have
\begin{equation}\label{eq:rhoprim}
 ({\rho}_{\lambda}'(h)f)(z)=\exp \left(i\lambda c_0+\tfrac{\lambda}{2}\overline {s(z_0)}z-\tfrac{\lambda}{4}\vert z_0\vert^2\right)\,f(z- s(z_0)) \end{equation}
for each $h=((z_0,\bar{z_0}), c_0)\in H_n'$ and $z\in {\mathbb C}^n$.

Define also $\sigma'$ by $\sigma'(k):=\sigma(j(k))$. From Proposition \ref{propsigma}, we deduce that
\begin{equation}\label{eq:interprim}{\rho}_{\lambda}'(k\cdot h)\sigma'(k)=\sigma'(k){\rho}_{\lambda}'(h), \quad h\in H_n', \,k\in SU(p,q).
\end{equation}

\subsection{Groups of Jacobi type} The Jacobi group $G=H_n\rtimes S$ has been introduced in Section \ref{sec:3}. Recall that $S_0=\{j(k)\,:\,k\in SU(p,q)\}$. Then $G_0:=H_n\rtimes S_0$
is a subgroup of $G$. Also, let $G':=H_n'\rtimes SU(p,q)$. The group $G'$ is called the \textit{canonical group} in \cite{Low}. The elements of $G'$ are written as
$((z,{\bar
z}),c,k)$ where $z\in {\mathbb C}^n$, $c\in {\mathbb R}$ and $k\in
SU(p,q)$ and the multiplication of $G$ is 
\begin{equation*}((z,{\bar
z}),c,k)\cdot ((z',{\bar z'}),c',k')=((z,{\bar z})+k(z',{\bar
z'}),c+c'+\tfrac{1}{2}\omega' ((z,{\bar z}),k(z',{\bar
z'})),kk').\end{equation*} 

Then the map
\begin{equation*}\tilde{j}:\, ((z,{\bar z}),c,k) \rightarrow ((s(z),\overline {s(z)}),c,j(k))
\end{equation*}
is a group isomorphism from $G'$ onto $G_0$.

Starting from the extended metaplectic representation $\pi$ of $G$, we can define the extended harmonic representation $\pi'$ of $G'$ via $\pi'(g):=\pi(\tilde{j}(g))$ or equivalently, via
\begin{equation*}\pi'((z,{\bar z}),c,k):=\pi((s(z),\overline {s(z)}),c,j(k)).\end{equation*}
Then we have
\begin{equation*}\pi'(h,k)=\pi(\tilde{s}^{-1}(h),j(k))=\rho_{\lambda}(\tilde{s}^{-1}(h))\sigma(j(k))=\rho_{\lambda}'(h)\sigma'(k)\end{equation*}
for each $h\in H_n'$ and $k\in SU(p,q)$.

\subsection{Kernel of $\sigma'(k)$} We deduce the kernel of $\sigma'(k)$ for $k\in SU(p,q)$ from that of $\sigma(j(k))$ and recover \cite[Proposition 7.2]{CaHarm}.

\begin{proposition}\label{prop:kersigmaprim}  Let $k=\bigl(\begin{smallmatrix} A&B\\
C&D\end{smallmatrix}\bigr)\in SU(p,q)$. Then the kernel of $\sigma'(k)$ is given by
\begin{equation*}
b_k'(z,w):=(\Det A)^{-1} \exp \tfrac{\lambda}{2}\left( -({\overline D}^{-1}{\overline C}\bar{w_1})\bar{w_2}+({\overline D}^{-1}z_2)\bar{w_2}+(A^{-1}z_1)\bar{w_1}+
z_1({\overline B}({\overline D})^{-1}z_2) \right)\end{equation*}
where $z=(z_1,z_2), w=(w_1,w_2)$ with $z_1,w_1\in {\mathbb C}^p$ and 
$z_2,w_2\in {\mathbb C}^q$. 
\end{proposition}

\begin{proof} Let $k=\bigl(\begin{smallmatrix} A&B\\
C&D\end{smallmatrix}\bigr)\in SU(p,q)$. Let $P=\bigl(\begin{smallmatrix} A&0\\
0&{\overline D}\end{smallmatrix}\bigr)$ and $Q=\bigl(\begin{smallmatrix} 0&B\\
{\overline C}&0\end{smallmatrix}\bigr)$. Then, by Equation \ref{eq:bk}, $\sigma(j(k))$ has kernel
\begin{equation*}b_{j(k)}(z,w)=(\Det P)^{-1/2}\exp \left(\tfrac{\lambda}{4}\left(
z({\bar Q}P^{-1}z)+2(P^{-1}z){\bar w}-{\bar w}(P^{-1}Q{\bar w})\right)\right).\end{equation*}

First, note that from the decomposition
\begin{equation*} \begin{pmatrix}A&B\\
C&D\end{pmatrix}=\begin{pmatrix}I_p&0\\
CA^{-1}&I_q\end{pmatrix}\begin{pmatrix}A&0\\
0&D-CA^{-1}B\end{pmatrix}\begin{pmatrix}I_p&A^{-1}B\\
0&I_q\end{pmatrix} \end{equation*}
we get $\Det(A)\Det(D-CA^{-1}B)=1$. By using the identities  
$D^{\star}C=B^{\star}A$ and $D^{\ast}D-B^{\ast}B=I_q$, we can write
\begin{equation*}\Det(D^{\star})\Det(D-CA^{-1}B)=\Det(D^{\star}D-D^{\star}CA^{-1}B)=1.
\end{equation*} Consequently, we get $\Det(A)=\Det(D^{\ast})$ hence $\Det(P)=(\Det A)^2$.

On the other hand, we can write
\begin{align*}z({\bar Q}P^{-1}z)&=\begin{pmatrix}z_1&z_2\end{pmatrix}\begin{pmatrix}0&{\overline B}({\overline D})^{-1}\\CA^{-1}& 0\end{pmatrix}
\begin{pmatrix}z_1\\z_2\end{pmatrix}\\
&=z_1({\overline B}({\overline D})^{-1}z_2)+z_2(CA^{-1}z_1)\\
&=2z_1({\overline B}({\overline D})^{-1}z_2)
\end{align*}
since $A^{\star}B=C^{\star}D$ implies $A^t{\overline B}=C^t{\overline D}$, hence
\begin{equation*}z_2(CA^{-1}z_1)=z_1(((A^t)^{-1})C^tz_2)=z_1({\overline B}({\overline D})^{-1}z_2).\end{equation*}

Similarly, we have
\begin{equation*}(P^{-1}z){\bar w}=\bar{w_1}(A^{-1}z_1)+\bar{w_2}({\overline D}^{-1}z_2) \end{equation*}
and
\begin{equation*} {\bar w}(P^{-1}Q{\bar w})=\bar{w_1}(A^{-1}B\bar{w_2})+
\bar{w_2}({\overline D}^{-1}{\overline C}\bar{w_1})=2\bar{w_2}({\overline D}^{-1}{\overline C}\bar{w_1}) \end{equation*}
as a consequence of $DB^{\star}=CA^{\star}$.
The result hence follows.
\end{proof}

Remark that, as a consequence of Proposition \ref{prop:kersigmaprim}, $\sigma'$ is a representation of $SU(p,q)$ not only a projective one \cite{CaHarm}.

\section{Covariance of the complex Weyl correspondence} \label{sec:5}

Metaplectic covariance is a known property of the classical Weyl correspondence \cite{CR, Fo, Go}. In \cite{CaCov}, we proved that the complex Weyl correspondence $W$ is covariant with respect to the metaplectic representation $\sigma$ of $S$ and also with respect to the extended metaplectic representation $\pi$ of $G$. More precisely, we have
\begin{equation}\label{eq:covsig} W(\sigma(k_0)^{-1}A\sigma(k_0))(z)=W(A)(k_0z)
\end{equation}
for each Hilbert-Schmidt operator $A$ on ${\mathcal F}_{\lambda}$, each $k_0\in S$ and each
$z\in {\mathbb C}^n$. Taking $k_0=j(k)$ with $k\in SU(p,q)$ in Equation \ref{eq:covsig},
we obtain
\begin{equation*} W(\sigma(j(k))^{-1}A\sigma(j(k)))(z)=W(A)(j(k)z)
\end{equation*}
hence
\begin{equation*} W(\sigma'(k)^{-1}A\sigma'(k))(z)=W(A)(s(ks(z))).
\end{equation*} 
This leads us to consider the (modified) complex Weyl correspondence $W'$ defined
by
\begin{equation*} W'(A)(z):=W(A)(s(z)).
\end{equation*}
Then $W'$ has the covariance property
\begin{equation} \label{eq:covsigp} W'(\sigma'(k)^{-1}A\sigma'(k))(z)=W'(A)(kz).
\end{equation} for each Hilbert-Schmidt operator $A$ on ${\mathcal F}_{\lambda}$, each $k\in SU(p,q)$ and each
$z\in {\mathbb C}^n$. 

Now, we show that for each $k\in SU(p,q)$, $\sigma'(k)$ is determined up to a scalar factor
by the covariance property of $W'$.

\begin{lemma} \label{lem:eqfunct}  
Let $k\in SU(p,q)$. Then the operator $A_k$ 
on ${\mathcal F}_{\lambda}$ satisfies 
\begin{equation*}\rho'_{\lambda}(k\cdot h)A_k=A_k\rho'_{\lambda} (h)
\end{equation*} for each $h\in H_n'$ if and only if
its kernel $a_k(z,w):=k_{A_k}(z,w)$ satisfies the relation
\begin{equation}\label{eq:funct}
\exp  \left( -\tfrac{\lambda}{4}\vert kz_0\vert^2+\tfrac{\lambda}{2}\overline{s(kz_0)}z\right)a_k(z-s(kz_0),w)
=\exp \left( -\tfrac{\lambda}{4}\vert z_0\vert^2-\tfrac{\lambda}{2}s(z_0)\bar{w}\right)
a_k(z, w+s(z_0))\end{equation}
for each $z_0,z$ and $w$ in ${\mathbb C}^n$.
\end{lemma}

\begin{proof} Let $k\in SU(p,q)$ and $h\in H_n'$. We obtain the result by combining the relation
\begin{equation*}(A_kf)(z)=\int_{{\mathbb C}^n}a_k(z, w)f(w)\,
e^{-\lambda \vert
w\vert^2/2}\,d\mu_{\lambda} (w).
\end{equation*} 
with the formulas for $\rho_{\lambda}'(h)$ and $\rho_{\lambda}'(k\cdot h)$, see \cite[Proposition 7.1]{CaHarm}.
\end{proof}

\begin{proposition}\label{propcovcharac} Let $k\in SU(p,q)
$. Let $A_k$ be a bounded operator on
${\mathcal F}_{\lambda}$ such that 
\begin{equation}\label{eq:egal} W'(AA_k)(z)=W'(A_kA)(kz)\end{equation}
for each Hilbert-Schmidt operator $A$ on ${\mathcal F}_{\lambda}$ and each
$z\in {\mathbb C}^n$.
Then the kernel $a_k(z,w)$ of $A_k$ satisfies Equation \ref{eq:funct}. In particular, there exists a scalar $\alpha_k$ such that $A_k=\alpha_k\sigma'(k)$.
\end{proposition}

\begin{proof} Let $k\in SU(p,q)$ and let $A$ be an Hilbert-Schmidt operator on ${\mathcal F}_{\lambda}$. The kernel of $AA_k$ is given by
\begin{equation*}k_{AA_k}(z,w)=\int_{{\mathbb C}^n}k_A(z,u)a_k(u,w)
e^{-\lambda \vert u\vert^2/2}\,d\mu_{\lambda}(u)\end{equation*}
Then we have
\begin{align*}
&W'(AA_k)(z)=2^n\,\int_{{\mathbb C}^n}k_{AA_k}(s(z)+w,s(z)-w)\\
&\times
\exp \left( \tfrac{\lambda}{2} (-\vert z\vert^2-\vert w\vert^2+s(z){\bar w}-s({\bar z})w)\right)
\,d\mu_{\lambda}(w)\\
&=2^n\,\int_{{\mathbb C}^{2n}}k_A(s(z)+w,u)a_k(u,s(z)-w)\\
&\times
\exp \left( \tfrac{\lambda}{2} (-\vert z\vert^2-\vert w\vert^2+s(z){\bar w}-s({\bar z})w-\vert u\vert^2)\right)
\,d\mu_{\lambda}(u)d\mu_{\lambda}(w)\\
&=2^n\,\int_{{\mathbb C}^{2n}}k_A(u,w)a_k(w,2s(z)-u)
\exp \left( \tfrac{\lambda}{2} (-2\vert z\vert^2-\vert w\vert^2-\vert u\vert^2+2s(z){\bar u})\right)
\,d\mu_{\lambda}(u)d\mu_{\lambda}(w)
\end{align*} after having performed the change of variables $w\rightarrow u-s(z)$ and $u\rightarrow w$. 

By proceeding similarly, we also obtain
\begin{align*}
W'(A_kA)(kz)=&2^n\,\int_{{\mathbb C}^{2n}}k_A(u,w)a_k(2s(kz)-w,u)\\
&\times \exp \left( \tfrac{\lambda}{2} (-2\vert kz\vert^2-\vert w\vert^2-\vert u\vert^2+2w\overline{s(kz)})\right)\,d\mu_{\lambda}(u)d\mu_{\lambda}(w).
\end{align*}
Thus Equation \ref{eq:egal} implies that
\begin{equation*}a_k(2s(kz)-w,u)
\exp \left( {\lambda} (-\vert kz\vert^2+w\overline{s(kz)})\right)
=a_k(w,2s(z)-u)
\exp \left( {\lambda} (-\vert z\vert^2+s(z){\bar u})\right)
\end{equation*} 
for each $u, z, w\in {\mathbb C}^{n}$.

By making the changes $z\rightarrow \tfrac{1}{2}z_0$, $w\rightarrow z$ and $u \rightarrow-w$
in the preceding equation, we get
\begin{equation}\label{eq:fin}
\exp  \left( -\tfrac{\lambda}{4}\vert kz_0\vert^2+\tfrac{\lambda}{2}z\overline{s(kz_0)}\right)a_k(s(kz_0)-z,-w)
=\exp \left( -\tfrac{\lambda}{4}\vert z_0\vert^2-\tfrac{\lambda}{2}\bar{w}s(z_0)\right)
a_k(z, w+s(z_0))\end{equation}
for each $z_0,z$ and $w$ in ${\mathbb C}^n$.
In particular, for $z_0=0$, we get $a_k(-z,-w)=a_k(z,w)$. This proves that Equation \ref{eq:fin} is exactly the same as Equation \ref{eq:funct}, hence the result. 
\end{proof}
Now, we establish that $W'$ is also covariant with respect to $\pi'$. Let us introduce the action of $H'_n$ on ${\mathbb C}^n$ defined by $h\cdot z=z+z_0$ where $h=((z_0, \bar{z_0}),c_0)$ and the action of $G'$ on ${\mathbb C}^n$ defined by
\begin{equation*}g\cdot z =h\cdot (kz)=kz+z_0,\quad g=(h,k),\, h=((z_0, \bar{z_0}),c_0). \end{equation*}

\begin{proposition} \label{propcovpip} The map $W'$ is covariant with respect to $\pi'$,
that is, we have
\begin{equation} \label{eq:covpip} W'(\pi'(g)^{-1}A\pi'(g))(z)=W'(A)(g\cdot z).
\end{equation} for each Hilbert-Schmidt operator $A$ on ${\mathcal F}_{\lambda}$, each $g\in G'$ and each $z\in {\mathbb C}^n$. \end{proposition}

\begin{proof} The map $W$ is covariant with respect to $\rho_{\lambda}$ by construction, see Section \ref{sec:3}. Then $W'$ is covariant with respect to $\rho_{\lambda}'$, that is,
\begin{equation*} W'(\rho_{\lambda}'(h)^{-1}A\rho_{\lambda}'(h))(z)=W'(A)(h\cdot z) \end{equation*} for each Hilbert-Schmidt operator $A$ on ${\mathcal F}_{\lambda}$, each $h\in H_n'$ and each $z\in {\mathbb C}^n$. By combining this covariance property with
the covariance of $W'$ with respect to $\sigma'$ (see Equation \ref{eq:covsigp}) we get the desired result.
\end{proof}

\section{Complex Weyl symbols of representation operators} \label{sec:6}

We first recall some results from \cite{CaComp} and \cite{CaExt} where we gave some explicit formulas for $W(\sigma(k))$, $k\in S$ and $W(\pi(g))$, $g\in G$.

For each $k=\bigl(\begin{smallmatrix} P&Q\\
{\bar Q}&{\bar P} \end{smallmatrix}\bigr)\in S$, let us define the scalar $c_n(k)$ by
\begin{align*}
c_n(k)&=2^n(\Det(I_{2n}+k))^{-1/2}\,\rm{ if }\, \Det(I_{2n}+k)>0;\\
c_n(k)&=-i2^n\vert \Det(I_{2n}+k)\vert^{-1/2}\, \rm{ if } \, \Det(I_{2n}+k)<0\, \rm{and}\,
\Arg(\Det(P))\in ]0,\pi[ ;\\
c_n(k)&=i2^n\vert \Det(I_{2n}+k)\vert^{-1/2}\, \rm{ if } \, \Det(I_{2n}+k)<0\,  \rm{and} \,
\Arg(\Det(P))\in ]-\pi,0[,\end{align*}
where we denote by $\Arg(z)$ the principal argument of $z\in {\mathbb C}$.
Also, let $J=\bigl(\begin{smallmatrix} 0&I_n\\
-I_n&0 \end{smallmatrix}\bigr)$.

\begin{proposition} \label{proprapp} {\rm{\cite{CaComp, CaExt}}}
Let $k\in S$ such that $\Det(I_{2n}+k)\not= 0$. Let $g=((z_0,\bar {z_0}),c_0,k)\in G$.
For each $z\in {\mathbb C}^n$, we have
\begin{align*} W&(\pi(g))(z)=c_n(k) \exp(i\lambda c_0)\,
\exp \left( \tfrac{\lambda}{2}\begin{pmatrix}z&
{\bar z}\end{pmatrix}J(k-I_{2n})(k+I_{2n})^{-1}
\begin{pmatrix}z\\ \bar {z}\end{pmatrix}\right)\\
\times & 
\exp \left( \lambda \begin{pmatrix}z&
{\bar z}\end{pmatrix}J(k+I_{2n})^{-1}
\begin{pmatrix}z_0\\ \bar{z_0}\end{pmatrix}\right)
\exp \left( \tfrac{\lambda}{8}\begin{pmatrix}z_0&
\bar{ z_0}\end{pmatrix}J(k-I_{2n})(k+I_{2n})^{-1}
\begin{pmatrix}z_0\\ \bar{z_0}\end{pmatrix}\right).
\end{align*}

In particular, for $k\in S$, we have
\begin{equation*}W(\sigma(k))(z)=c_n(k) \exp \left( \tfrac{\lambda}{2}\begin{pmatrix}z&
{\bar z}\end{pmatrix}J(k-I_{2n})
(k+I_{2n})^{-1}\begin{pmatrix}z\\{\bar z}\end{pmatrix}\right).\end{equation*}
\end{proposition}

Now, let $g=(h,k)\in G'$ with $h=((z_0,\bar{z_0}),c_0)\in H_n'$ and $k\in SU(p,q)$. 
Note that for each $z\in {\mathbb C}^n$ we have
\begin{align*} W'(\pi'(g))&(z)=W(\pi'(g))(s(z))=W(\pi(\tilde{j}(g)))(s(z))\\
&=W(\pi((z_0,\bar{z_0}),c_0,j(k))(s(z)).\end{align*}
Also, we have $\Det(j(k)+I_{2n})=\vert \Det (k+I_n)\vert^2$ hence
$c_n(j(k))= 2^n\vert \Det (k+I_n)\vert^{-1}$.

Then from Proposition \ref{proprapp}, we can deduce the following result.

\begin{proposition} \label{propWpsymb} 
Let $k\in SU(p,q)$ such that $\Det(I_{n}+k)\not= 0$. Let $g=((z_0,\bar{z_0}),c_0,k)\in G'$.
For each $z\in {\mathbb C}^n$, we have
\begin{align*} W'&(\pi'(g))(z)= 2^n\vert \Det (k+I_n)\vert^{-1} \exp(i\lambda c_0)\\
\times &
\exp \left( \tfrac{\lambda}{2}\begin{pmatrix}s(z)&
s({\bar z})\end{pmatrix}J(j(k)-I_{2n})(j(k)+I_{2n})^{-1}
\begin{pmatrix}s(z)\\ s(\bar {z})\end{pmatrix}\right)\\
\times & 
\exp \left( \lambda \begin{pmatrix}s(z)&
s({\bar z})\end{pmatrix}J(j(k)+I_{2n})^{-1}
\begin{pmatrix}s(z_0)\\ s(\bar{z_0})\end{pmatrix}\right)\\
\times &
\exp \left( \tfrac{\lambda}{8}\begin{pmatrix}s(z_0)&
s(\bar{z_0})\end{pmatrix}J(j(k)-I_{2n})(j(k)+I_{2n})^{-1}
\begin{pmatrix}s(z_0)\\ s(\bar{z_0})\end{pmatrix}\right).
\end{align*}
In particular, for $k\in SU(p,q)$, we have
\begin{equation*}W'(\sigma'(k))(z)=2^n\vert \Det (k+I_n)\vert^{-1} \exp \left( \tfrac{\lambda}{2}\begin{pmatrix}s(z)&
s({\bar z})\end{pmatrix}J(j(k)-I_{2n})
(j(k)+I_{2n})^{-1}\begin{pmatrix}s(z)\\s({\bar z})\end{pmatrix}\right).\end{equation*}
\end{proposition}

Note that since  for each $k\in S$ we have the relation
\begin{equation*}2J(k+I_{2n})^{-1}+J(k-I_{2n})(k+I_{2n})^{-1}=J \end{equation*}
and for each $z\in {\mathbb C}^n$ we have 
\begin{equation*}\begin{pmatrix}z&{\bar z}\end{pmatrix}J\begin{pmatrix}z\\{\bar z}\end{pmatrix}=0,\end{equation*} we can write the preceding formula for $W'(\pi'(g))(z)$ in a slightly different form, that is,

\begin{align*} W'&(\pi'(g))(z)= 2^n\vert \Det (k+I_n)\vert^{-1} \exp(i\lambda c_0)\\
\times &
\exp \left( -\lambda \begin{pmatrix}s(z)&
s({\bar z})\end{pmatrix}J(j(k)+I_{2n})^{-1}
\begin{pmatrix}s(z)\\ s(\bar{z})\end{pmatrix}\right)\\
\times & 
\exp \left( \lambda \begin{pmatrix}s(z)&
s({\bar z})\end{pmatrix}J(j(k)+I_{2n})^{-1}
\begin{pmatrix}s(z_0)\\ s(\bar{z_0})\end{pmatrix}\right)\\
\times &
\exp \left( -\tfrac{\lambda}{4}\begin{pmatrix}s(z_0)&
s(\bar{z_0})\end{pmatrix}J(j(k)+I_{2n})^{-1}
\begin{pmatrix}s(z_0)\\ s(\bar{z_0})\end{pmatrix}\right).
\end{align*}

We can also compute the complex Weyl symbols of the differential representation operators
starting from a result of \cite{CaExt}. We denote by ${\mathfrak g}'$ the Lie algebra of $G'$.

\begin{proposition}\label{proprapp2} {\rm{\cite{CaExt}}} Let $X=((z_0,\bar{z_0}),c_0,Y)\in {\mathfrak g}$ with $Y=\bigl(\begin{smallmatrix} P&Q\\
{\bar Q}&{\bar P} \end{smallmatrix}\bigr)\in {\mathfrak s}{\mathfrak u}(p,q)$. Then we have
\begin{equation*}W(d\pi(X))(z)=i\lambda c_0+\tfrac{\lambda}{2}(\bar{z_0}z-z_0{\bar z})+
\tfrac{\lambda}{4}(z({\bar Q}z)-{\bar z}(Q{\bar z})-2(Pz){\bar z})
\end{equation*} for each $z\in {\mathbb C}^n$.
\end{proposition}

\begin{proposition} \label{propWdpsymb} Let $X=((z_0,\bar{z_0}),c_0,Y)\in {\mathfrak g}'$ with $Y=\bigl(\begin{smallmatrix} A&B\\
C&D \end{smallmatrix}\bigr)\in {\mathfrak s}{\mathfrak u}(p,q)$. Then we have
\begin{equation*}W'(d\pi'(X))(z)=i\lambda c_0+\tfrac{\lambda}{2}(s(\bar{z_0})s(z)-s(z_0)s({\bar z}))+
\tfrac{\lambda}{2}(-\bar{z_1}(Az_1)+\bar{z_2}(Dz_2)-\bar{z_1}(Bz_2)+\bar{z_2}(Cz_1))
\end{equation*} for each $z\in {\mathbb C}^n$. 
In particular, we have
\begin{equation*}W'(d\sigma'(Y))(z)=\tfrac{\lambda}{2}(-\bar{z_1}(Az_1)+\bar{z_2}(Dz_2)
-\bar{z_1}(Bz_2)+\bar{z_2}(Cz_1))
\end{equation*} for each $z\in {\mathbb C}^n$. 
\end{proposition}

\begin{proof} Let $X=((z_0,\bar{z_0}),c_0,Y)\in {\mathfrak g}'$ with $Y=\bigl(\begin{smallmatrix} A&B\\
C&D \end{smallmatrix}\bigr)\in {\mathfrak s}{\mathfrak u}(p,q)$. Let $Y'=\bigl(\begin{smallmatrix} P&Q\\
{\bar Q}&{\bar P} \end{smallmatrix}\bigr)\in {\mathfrak s}$ where $P=
\bigl(\begin{smallmatrix} A&0\\
0&{\bar D} \end{smallmatrix}\bigr)$ and $Q=\bigl(\begin{smallmatrix} 0&B\\
{\bar C}&0 \end{smallmatrix}\bigr)$. Then we have
\begin{align*}W'&(d\pi'(X))(z)=W(d\pi'(X))(s(z))=W(d\pi((s(z_0),s(\bar{z_0}),c_0,Y'))(s(z))\\
&=i\lambda c_0+\tfrac{\lambda}{2}(s(\bar{z_0})s(z)-s(z_0)s({\bar z}))
+\tfrac{\lambda}{4}(s(z)({\bar Q}s(z))-s({\bar z})(Qs({\bar z}))-2(Ps(z))s({\bar z}))
\end{align*}
by Proposition \ref{proprapp2}.

Note that, since $D^{\star}=-D$ and $B^{\star}=C$, we have
\begin{equation*}(Ps(z))s({\bar z})=\bar{z_1}(Az_1)+z_2({\bar D}\bar{z_2})=\bar {z_1}(Az_1)-(Dz_2)\bar{z_2}
\end{equation*}
and
\begin{equation*}s(z)({\bar Q}s(z))=z_1({\bar B}\bar{z_2})+\bar{z_2}(Cz_1)=2\bar{z_2}(Cz_1)
\end{equation*}
hence
\begin{equation*}s({\bar z})(Qs({\bar z}))=2z_2({\bar C}\bar {z_1})=2(Bz_2)\bar {z_1}.
\end{equation*}
The result follows.
\end{proof} 

\section{Coadjoint orbits associated with representations } \label{sec:7}
In this section, we use $W'$ in order to connect  $\pi'$ with a coadjoint orbit
of $G'$. In physics terminology, this is a \textit{dequantization process}. We first present a known result connecting $\rho_{\lambda}'$ to a coadjoint orbit of $H'_n$ by using $W'$, see for instance \cite{CaTo,CaTs} and, for the analogous result involving the classical Weyl correspondence, \cite{Wild}. In fact, the considered coadjoint orbit of $H'_n$
is also associated with $\rho_{\lambda}'$ by the Kirillov-Kostant method of orbits \cite{Kir}.

Let ${\mathfrak h}_n'$ be the Lie algebra of $H_n'$ and $({\mathfrak h}'_n)^{\ast}$ the dual of ${\mathfrak h}_n'$.

\begin{proposition}\label{proppsi0} \begin{enumerate}
\item There exists a map $\psi_0:{\mathbb C}^n\rightarrow ({\mathfrak h}'_n)^{\ast}$ such that
\begin{equation*}W'(d\rho_{\lambda}'(X))(z)=i\langle \psi_0(z), X\rangle\end{equation*}
for each $X\in  {\mathfrak h}'_n$ and each $z\in {\mathbb C}^n$. Then we have
\begin{equation*}\psi_0(h\cdot z)=\Ad^{\ast}(h)\,\psi_0(z)\end{equation*}
for each $h\in H'_n$ and each $z\in {\mathbb C}^n$;
\item Let $\xi_0\in ({\mathfrak h}'_n)^{\ast}$ defined by $\langle \xi_0, ((a,{\bar a}),c)\rangle=\lambda c$. Then
$\psi_0$ is a bijection from ${\mathbb C}^n$ onto the orbit of $\xi_0$
for the coadjoint action of $H'_n$ on $({\mathfrak h}'_n)^{\ast}$.
\end{enumerate}
\end{proposition}

\begin{proof}
For each $z\in {\mathbb C}^n$ the linear form defined on ${\mathfrak h}'_n$ by
$X\rightarrow -iW(d\rho_{\lambda}'(X))(z)$ is real-valued then it is an element $\psi_0( z)$ in $({\mathfrak h}'_n)^{\ast}$.

By covariance of $W'$ with respect to $\rho'_{\lambda}$, we have, for each $h\in H'_n$, $X\in  {\mathfrak h}'_n$ and $z\in {\mathbb C}^n$,  
\begin{align*}\langle \psi_0(h\cdot z), X\rangle &=-iW'(d\rho'_{\lambda}(X))(h\cdot z)\\
&=-iW'(\rho'_{\lambda}(h)^{-1}d\rho'_{\lambda}(X)\rho'_{\lambda}(h))(z)\\
&=-iW(d\rho'_{\lambda}(\Ad(h)^{-1}X))(z)\\
&=\langle \psi_0(z), \Ad(h)^{-1}X\rangle\\
&= \langle \Ad^{\ast}(h)\psi_0(z), X\rangle
\end{align*} hence $ \psi_0(h\cdot z)=\Ad^{\ast}(h)\psi_0(z)$.
The rest of the proposition can be easily verified.
\end{proof}

Now we aim to extend the preceding proposition to $\pi'$.

We identify $SU(p,q)$-equivariantly the dual ${{\mathfrak s}{\mathfrak u}(p,q)}^{\ast}$ of ${\mathfrak s}{\mathfrak u}(p,q)$ by using the trace form defined by $\langle X, Y\rangle:=\Tr(XY)$ for $X,Y \in {\mathfrak s}{\mathfrak u}(p,q)$. 

Let us denote by $\xi= ((u,{\bar u}),d,Y)$ the element of $({\mathfrak g}')^{\ast}$ defined as follows. For each $X=((a, {\bar a}),c, X_1) \in {\mathfrak g}'$, we have
\begin{equation*}\langle (\xi, ( (a, {\bar a}),c, X_1) )\rangle
:=\omega'((u,{\bar u}), ((a, {\bar a}))+cd+\Tr(X_1Y).\end{equation*}

\begin{proposition}\label{proppsi} \begin{enumerate}
\item  Let $\psi: {\mathbb C}^n\rightarrow  ({\mathfrak g}')^{\ast}$ defined by
\begin{equation*}W'(d\pi'(X))(z)=i\langle \psi(z), X\rangle\end{equation*}
for each $X\in  {\mathfrak g}'$ and each $z\in {\mathbb C}^n$. Then we have
\begin{equation*}\psi(g\cdot  z)=\Ad^{\ast}(g)\,\psi(z)\end{equation*}
for each $g\in G'$ and each $z\in {\mathbb C}^n$;

\item For each $z\in {\mathbb C}$, we have 
\begin{equation*}\psi(z)=\left( -\lambda (z, {\bar z}),\lambda, \tfrac{i\lambda}{2}\begin{pmatrix}z_1\bar {z_1}^t-(\vert z_1\vert^2-\vert z_2\vert^2)I_p& -z_1 \bar {z_2}^t\\z_2\bar {z_1}^t&-z_2\bar {z_2}^t-(\vert z_1\vert^2-\vert z_2\vert^2)I_q \end{pmatrix}\right).\end{equation*}
The map $\psi$ is a bijection from ${\mathbb C}^n$ onto the orbit ${\mathcal O}(\xi_1)$ of
$\xi_1:=((0,0),\lambda, 0)\in ({\mathfrak g}')^{\ast}$ for the coadjoint action of $G$.
\end{enumerate}
\end{proposition}

\begin{proof} (1) The proof follows the same lines as the proof of the first assertion of Proposition \ref{proppsi0}.

(2) Let $X=((z_0,\bar{z_0}),c_0,Y)\in {\mathfrak g}'$ with $Y=\bigl(\begin{smallmatrix} A&B\\
C&D \end{smallmatrix}\bigr)\in {\mathfrak s}{\mathfrak u}(p,q)$. By Proposition \ref{propWdpsymb}, we have
\begin{align*}-iW'(&d\pi'(X))(z)=\lambda c_0-i\tfrac{\lambda}{2}(s(\bar {z_0})s(z)-s(z_0)s({\bar z}))\\
+i&
\tfrac{\lambda}{2}(\bar{z_1}(Az_1)-\bar{z_2}(Dz_2)+\bar{z_1}(Bz_2)-\bar{z_2}(Cz_1))
\end{align*} for each $z\in {\mathbb C}^n$.

Let us define, for $z\in {\mathbb C}^n$
\begin{equation*}M(z)=\begin{pmatrix}z_1\bar {z_1}^t& -z_1 \bar {z_2}^t\\z_2\bar {z_1}^t&-z_2\bar {z_2}^t\end{pmatrix}.\end{equation*} 
Then, for each $Y=\bigl(\begin{smallmatrix} A&B\\
C&D \end{smallmatrix}\bigr)\in {\mathfrak s}{\mathfrak u}(p,q)$, we have
\begin{align*}\Tr(M(z)Y)&=\Tr(z_1\bar{ z_1}^tA-z_1 \bar {z_2}^tC)+\Tr(z_2\bar {z_1}^tB-
 z_2\bar{z_2}^tD)\\
&=\bar{z_1}(Az_1)-\bar{z_2}(Dz_2)+\bar{z_1}(Bz_2)-\bar{z_2}(Cz_1).\end{align*}
Since $\Tr(Y)=0$ for each $Y\in {\mathfrak s}{\mathfrak u}(p,q)$, we also have
\begin{equation*}\Tr(M(z)Y)=\Tr((M(z)-\Tr(M(z))I_n)Y)\end{equation*}
where
\begin{equation*}i(M(z)-\Tr(M(z))I_n)\in {\mathfrak s}{\mathfrak u}(p,q) \end{equation*}
and $\Tr(M(z))=\vert z_1\vert^2-\vert z_2\vert^2$.

On the other hand, we also have
\begin{equation*}-i\tfrac{\lambda}{2}(s(\bar {z_0})s(z)-s(z_0)s({\bar z}))=
-{\lambda}\omega'((z, {\bar z}),(z_0, \bar {z_0})).\end{equation*}
Then we get the desired expression for $\psi(z)$. Moreover, it is clear that $\psi$ is injective.
Since $\Ad^{\ast}(g)\xi_1=\psi(g\cdot 0)$ for each $g\in G'$, we have that ${\mathcal O}(\xi_1)$ is contained in the image of $\psi$. Conversely, each $z\in {\mathbb C}^n$ can be written as $z=g_z\cdot 0$ where $g_z:=((z,\bar {z}),0,I_n)$, hence $\psi(z)=\Ad^{\ast}(g)\psi(0)$. This proves that the image of $\psi$ is ${\mathcal O}(\xi_1)$.
\end{proof}

Finally, we interpret $W'$ in terms of the so-called \textit{Stratonovich-Weyl correspondence}
\cite{St}. The following definition is taken from \cite{GB, GVS}.

\begin{definition}  \label{def1} Let $G_0$ be a Lie group and
let $\pi_0$ be a unitary representation of $G_0$ on a Hilbert space $\mathcal
H$. Let $M$ be a homogeneous $G_0$-space and $\mu_0$ 
a (suitably normalized) $G_0$-invariant measure on $M$. Then a
\textit{Stratonovich-Weyl correspondence} for the triple $(G_0,\pi_0, M)$ is an
isomorphism $W_0$ from a vector space of operators on $\mathcal H$ to
a vector space of (generalized) functions on $M$ satisfying the following
properties:

\begin{enumerate}

\item Reality: the function $W_0(A^{\ast})$ is the complex-conjugate of $W_0(A)$;

\item Covariance: we have $W_0(\pi_0 (g)\,A\,\pi_0 (g)^{-1})(x)=W_0(A)(g^{-1}\cdot x)$;

\item Unitarity: we have
\begin{equation*}\int_M\,W_0(A)(x)W_0(B)(x)\,d\mu_0 (x)=\Tr(AB).
\end{equation*}

\end{enumerate} \end{definition}

We can interpret our results within the setting of Definition \ref{def1}.
Let $\nu_{\lambda}$ denote the measure $\psi_{\ast}(\mu_{\lambda})$ on ${\mathcal O}(\xi_1)$. Also, let ${\mathcal L}_2({\mathcal F}_{\lambda})$ denote the space of all
Hilbert-Schmidt operators on ${\mathcal F}_{\lambda}$. 

\begin{proposition}\label{propSW} \begin{enumerate}
\item The map $W':{\mathcal
L}_2({\mathcal F}_{\lambda})\rightarrow L^2({\mathbb C}^n,\mu_{\lambda})$
is a Stratonovich-Weyl correspondence for the triple $( G',\pi',
{\mathbb C}^n)$;
\item The map $W_1:{\mathcal
L}_2({\mathcal F}_{\lambda})\rightarrow L^2({\mathcal O}(\xi_1),\nu_{\lambda})$
defined by $W_1(A)=W'(A)\circ \psi^{-1}$
is a Stratonovich-Weyl correspondence for the triple $( G',\pi',
{\mathcal O}(\xi_1))$.
\end{enumerate}
\end{proposition}

\begin{proof}  (1) is just a consequence of the covariance of $W'$ with respect to $\pi'$, see Proposition \ref{propcovpip} and of the unitarity of  $W':{\mathcal
L}_2({\mathcal F}_{\lambda})\rightarrow L^2({\mathbb C},\mu_{\lambda})$, see \cite{CaTs}.

(2) follows from (1).
\end{proof}


\begin{thebibliography}{2}


\bibitem{AU1} Arazy, J. and Upmeier, H., Weyl Calculus for
Complex and Real Symmetric Domains, Harmonic analysis on complex
homogeneous domains and Lie groups (Rome, 2001). Atti Accad. Naz.
Lincei Cl. Sci. Fis. Mat. Natur. Rend. Lincei (9) Mat. Appl. 13, no
3-4 (2002), 165--181.

\bibitem{Barg} Bargmann, V., Group representations on Hilbert spaces of analytic functions. Analytic methods in mathematical physics (Sympos., Indiana Univ., Bloomington, Ind., 1968), pp. 27--63. Gordon and Breach, New York, 1970.

\bibitem{Bern} Berndt, R. and Schmidt, R.,  Elements of the
representation theory of the Jacobi group, Progress in Mathematics
163, Birkh\"auser Verlag, Basel, 1998.

\bibitem{CaPad2} Cahen, B., Berezin transform and Stratonovich-Weyl correspondence for the multi-dimensional Jacobi group,
Rend. Semin. Mat. Univ. Padova 136 (2016), 69-93.

\bibitem{CaTo} Cahen, B., Weyl calculus on the Fock space and Stratonovich-Weyl correspondence for Heisenberg motion groups, Rend. Semin. Mat. Univ. Politec. Torino 76 (2018), 63-79.

\bibitem{CaTs} Cahen, B., The complex Weyl calculus as a Stratonovich-Weyl correspondence  for the diamond group, Tsukuba J. Math. 44 (2020), 121-137.

\bibitem{CaHarm} Cahen, B., A note on the harmonic representation of SU(p,q), Nihonkai Math. J. 33 (2022), 61-79.

\bibitem{CaComp} Cahen, B.,  Complex Weyl symbols of metaplectic operators: an elementary approach. Rend. Istit. Mat. Univ. Trieste 55 (2023), Art. No. 5, 27 pp.

\bibitem{CaExt} Cahen, B., Complex Weyl symbols of the extended metaplectic representation operators. Oper. Matrices 18 (2024), no. 2, 457--477.

\bibitem{CaHarm2} Cahen, B.,  Complex Weyl correspondence and harmonic representation of SU(p,q), Nihonkai Math. J. 35 (2024), to appear.

\bibitem{CaCov} Cahen, B., Metaplectic covariance of the complex Weyl correspondence and applications (2025), preprint.

\bibitem{CR} Combescure, M. and Robert, D., Coherent states and applications in mathematical physics, Theoretical and Mathematical Physics, Springer, Dordrecht, 2012.

\bibitem{Da} Davidson, M. G., The harmonic representation of $U(p,q)$
and its connection with the generalized unit disk, Pacific J. Math. 129 (1987), 33-55.

\bibitem{Fo} Folland, B.,  Harmonic Analysis in Phase Space,
Princeton Univ. Press, 1989.

\bibitem{GB} Gracia-Bond\`{i}a, J. M., Generalized Moyal quantization
on homogeneous symplectic spaces, Deformation theory and quantum
groups with applications to mathematical physics (Amherst, MA,
1990), 93--114, Contemp. Math., 134, Amer. Math. Soc., Providence,
RI, 1992.

\bibitem{Go} de Gosson, M. A. Symplectic methods in harmonic analysis and in mathematical physics. Pseudo-Differential Operators. Theory and Applications, 7. Birkhäuser/Springer Basel AG, Basel, 2011. 

\bibitem{GVS} Gracia-Bond\`{i}a, J. M., V\`{a}rilly, J. C. and Schempp, W.,
The Moyal representation of quantum mechanics and special function theory.
Acta Appl. Math. 18 (1990), 225-250.

\bibitem{GS} Guillemin, V. and Sternberg, S., Symplectic techniques in physics, Cambridge University Press, 1984.

\bibitem{Ho1} H\"ormander, L., The analysis of linear partial
differential operators, Vol. 3, Section 18.5, Springer-Verlag,
Berlin, Heidelberg, New-York, 1985.

\bibitem{Itz} Itzykson, C. Remarks on boson commutation rules, Comm. Math. Phys. 4 (1967), 92--122.

\bibitem{KVe} Kashiwara, M. and Vergne, M.,  On the Segal-Shale-Weil Representations and Harmonic Polynomials, Inventiones Math. 44 (1978), 1-47.

\bibitem{Kir} Kirillov, A. A., Lectures on the Orbit Method, Graduate
Studies in Mathematics Vol. 64, American Mathematical Society,
Providence, Rhode Island 2004. 

\bibitem{L}Lorch, J. D.,  An integral transform and ladder representations of $U(p,q)$,
Pacific J. Math. 186 (1998), 89-109.

\bibitem{LMN} Lorch, J. D., Mantini, L. A., Novak, J. D., Intertwining ladder representations for ${SU}(p,q)$ into Dolbeault cohomology. Noncommutative harmonic analysis, 395--418, Progr. Math., 220, Birkhäuser Boston, Boston, MA, 2004.

\bibitem{Low} Low, S. G., Representations of the canonical group, (the semidirect product of the unitary and Weyl-Heisenberg groups), acting as a dynamical group on noncommutative extended phase space,
J. Phys. A, Math. Gen. 35 (2002), 5711-5729.

\bibitem{Ne} Neeb, K-H., Holomorphy and Convexity in Lie Theory, de
Gruyter Expositions in Mathematics, Vol. 28, Walter de Gruyter,
Berlin, New-York 2000.

\bibitem{St} Stratonovich, R. L., On distributions in representation space,
Soviet Physics. JETP 4 (1957), 891--898.

\bibitem{Tay} Taylor, M. E.,  Noncommutative Harmonic Analysis, Mathematical
Surveys and Monographs 22, American Mathematical Society,
Providence, Rhode Island 1986.

\bibitem{Wild} Wildberger, N. J, Convexity and unitary representations of nilpotent Lie groups, Invent. Math. 98, no. 2 (1989), 281--292. 


\end{thebibliography}
\end{document}